\documentclass[11pt,a4paper]{article}

\usepackage[T1]{fontenc}
\usepackage[utf8]{inputenc}
\usepackage{lmodern}
\usepackage{amsmath,amssymb,amsthm,mathtools}
\usepackage[a4paper,margin=2.5cm]{geometry}
\usepackage{microtype}
\usepackage[colorlinks=true,linkcolor=blue,citecolor=blue,urlcolor=blue,hypertexnames=false]{hyperref}

\newcommand{\A}{\mathbb{A}}
\newcommand{\Q}{\mathbb{Q}}
\newcommand{\et}{\mathrm{\acute{e}t}}
\newcommand{\Zar}{\mathrm{Zar}}
\newcommand{\p}{\mathfrak{p}}
\newcommand{\q}{\mathfrak{q}}
\DeclareMathOperator{\Spec}{Spec}
\DeclareMathOperator{\Hom}{Hom}
\DeclareMathOperator{\Isom}{Isom}
\DeclareMathOperator{\Aut}{Aut}
\DeclareMathOperator{\Sym}{Sym}
\DeclareMathOperator{\trdeg}{tr.deg}
\DeclareMathOperator{\GL}{GL}
\DeclareMathOperator{\SL}{SL}
\DeclareMathOperator{\Sp}{Sp}
\DeclareMathOperator{\PGL}{PGL}

\theoremstyle{plain}
\newtheorem{theorem}{Theorem}[section]
\newtheorem{lemma}[theorem]{Lemma}
\theoremstyle{definition}
\newtheorem{question}{Question}
\newtheorem{conjecture}{Conjecture}

\title{A short exposition on $\A^2$-fibrations and locally trivial $\A^2$-forms}
\author{Parnashree Ghosh\\[2pt]
  \small{\it Department of Mathematics,}\\
\small{\it University of Neuch\^atel}\\
\small{\it Rue Emile Argand 11, Switzerland;}\\
\small{\it Department of Mathematics,}\\
\small{\it Indian Institute of Science}\\
\small{\it CV Raman Avenue, Bengaluru, 560012, India}\\
\small{\it email:  parnashree.ghosh@unine.ch, parnashreeg@iisc.ac.in, ghoshparnashree@gmail.com}}
\date{}

\begin{document}
\maketitle

\begin{abstract}
In this exposition, we explain the relation between $\A^2$-fibrations and
\'etale-locally trivial $\A^2$-forms. We discuss the recent developments on the
on triviality of $\A^2$-fibrations over Dedekind domains. We also discuss an
extension of the structure theorem for separable $\A^2$-forms over Dedekind
domains \cite{GG}: every \'etale-locally trivial $\A^2$-form over a
one-dimensional locally Noetherian normal scheme is Zariski-locally trivial.
\end{abstract}



\section{Introduction}

Throughout $k$ denotes a field. Every ring is assumed to be commutative ring
with unity. For a ring $R$, we denote by $R^{[n]}$ the polynomial ring in $n$
variables over $R$. Let $X$ be a scheme and $G\to X$ be a group scheme. One of
the basic problems of descent theory is to compare notions of local
triviality of $G$-torsors arising from different Grothendieck topologies.
Here we consider the comparison problem for two topologies: Zariski and
\'etale topologies. Since every Zariski covering is an \'etale covering,
Zariski local triviality always implies \'etale local triviality. But the
converse does not hold without additional hypotheses on $G$. The precise
problem is as follows:

\begin{question}\label{question:torsors}
When is every \'etale locally trivial $G$-torsor $P\to X$, locally trivial
with respect to Zariski topology as well?
\end{question}

In \cite{Serre}, Serre called a smooth algebraic group $G$ over a field
\emph{special} if every principal $G$-bundle which is locally trivial for the
\'etale topology is locally trivial for the Zariski topology. Equivalently,
for every $k$-scheme $X$, the natural map
\[
  H^1_{\Zar}(X,G)\longrightarrow H^1_{\et}(X,G)
\]
is surjective. Grothendieck subsequently classified special groups over an
algebraically closed field \cite{Grothendieck}. The standard examples include
$\GL_n$, $\SL_n$, and $\Sp_{2n}$, whereas groups such as $\PGL_n$ are not
special. We now describe the concept of $\A^n$-forms over $X$, as follows:

An \'etale-locally trivial $\A^n$-form over $X$ is an $X$-scheme $V\to X$
for which there exists an \'etale covering $\{U_i\to X\}$ and isomorphisms
\[
  V\times_X U_i\cong\A^n_{U_i}.
\]
Now note that the sheaf $\Isom_X(\A^n_X,V)$ is an \'etale-locally trivial
$\Aut_X(\A^n_X)$-torsor on the site $X_{\et}$. Let us clarify the relation
between the two notions of torsor used here. Any group scheme $G\to X$
represents a sheaf of groups $G$ on the \'etale site $X_{\et}$, given by
\[
  U\longmapsto G(U)=\Hom_X(U,G).
\]
A $G$-torsor which is locally trivial for the \'etale topology therefore
determines a torsor under the sheaf $G$ on $X_{\et}$. There is an important
difference of $\Aut_X(\A^n_X)$-torsors from torsors under group schemes: for
$n\geq2$, $\Aut(\A^n)$ is not an algebraic group of finite type.

Thus the following comparison problem for $\A^n$-forms is an extension of
Question~\ref{question:torsors}.

\begin{question}\label{question:forms}
Is every \'etale locally trivial $\A^n$-form over $X$ Zariski locally trivial?
\end{question}

Let $k$ be a field and $X$ be a $k$-scheme. An $X$-scheme $V$ is said to be a
separable $\A^n$-form over $X$, if there exist a separable field extension $L$
over $k$ such that
$V\times_{\Spec k}\Spec L\cong\A^n_{X_L}$.
We now note that separable $\A^n$-forms are \'etale locally trivial
$\A^n$-forms. Indeed, as $X_L\to X$ is an fpqc covering and
$V\times_{\Spec k}\Spec L\to X_L$ is an affine morphism, it follows that
$V\to X$ is an affine morphism by fpqc descent
(\cite[Lemma 35.23.15, Tag 02L5]{Stacks}).
Now $X$ attains a Zariski covering by affine schemes $\{U_i\to X\}_{i\in I}$
such that
$V_{U_i}\times_{\Spec k}\Spec L\cong\A^n_{U_i\times_{\Spec k}\Spec L}$,
where $V_{U_i}=V\times_X U_i$ is an affine scheme. Now since both $U_i$ and
$V_{U_i}$ are affine schemes and the morphism
$V_{U_i}\times\Spec L\to U_i\times\Spec L$ is finitely presented, there
exists a finite separable field extension $L_i$ of $k$ such that
\[
  V_{U_i}\times_{\Spec k}\Spec L_i
  \cong\A^n_{U_i\times_{\Spec k}\Spec L_i}
\]
(cf.\ \cite[Theorem 2.9]{GG}). Therefore,
$\{U_i\times_{\Spec k}\Spec L_i\to X\}$ is an \'etale covering of $X$ which
trivializes $V$. Thus separable $\A^n$-forms are special types of \'etale
locally trivial $\A^n$-forms. For $n=1$, separable $\A^1$-forms over fields
are trivial. In \cite{Dutta}, Dutta proved that separable $\A^1$-forms over an
arbitrary affine scheme $\Spec R$ is a vector bundle of rank one over
$\Spec R$, that means Zariski locally trivial. For $n=2$, Kambayashi's
celebrated theorem asserts that every separable $\A^2$-form over a field is
trivial \cite{Kambayashi}. For $n>2$, the triviality of arbitrary separable
$\A^n$-forms remains open. For $n=2$, Dutta observed that, in characteristic
zero, an $\A^2$-form over $\Spec R$, for a principal ideal domain $R$, is
trivial \cite{Dutta}. More recently, Ghosh and Gupta removed the
characteristic restriction for separable forms of this type \cite{GG}.
This has been established using the connection between the $\A^2$-fibrations
and separable $\A^2$-forms. We briefly discuss this below:

An $X$ scheme $V$, given by $\pi\colon V\to X$ is said to be an
$\A^n$-fibration over $X$, if $\pi$ is a flat, affine morphism of finite
presentation such that every scheme theoretic fiber of $\pi$ is isomorphic
to $\A^n$. In the affine setup, if $X=\Spec R$ and $V=\Spec A$, then we say
$A$ is an $\A^n$-fibration over $R$, if $A$ is a finitely presented, flat
$R$-algebra such that for every prime ideal $\p\in\Spec R$,
\[
  A\otimes_R R_{\p}/\p R_{\p}
  \cong (R_{\p}/\p R_{\p})^{[n]}.
\]
The famous Dolgachev--Weisfeiler conjecture states the following:

\begin{conjecture}\label{conjecture:DW}
Over a regular local ring $R$, every $\A^n$-fibration is necessarily a
polynomial ring over $R$.
\end{conjecture}

The conjecture holds for $n=1$ (\cite{KM}, \cite{KW}). Sathaye proved that
every $\A^2$-fibration over a discrete valuation ring (DVR) containing $\Q$
is trivial \cite{Sathaye}. Asanuma subsequently constructed nontrivial
$\A^2$-fibrations over discrete valuation rings not containing $\Q$
\cite{Asanuma}. The recent work of Ghosh and Gupta establishes the following
criterion for triviality of $\A^2$-fibrations over DVR
\cite[Theorem 2.5]{GG}:

\begin{theorem}\label{theorem:DVR}
Let $(R,\pi)$ be a DVR and let $A$ be an $\A^2$-fibration over $R$. Let
$K:=R[1/\pi]$ and let $L$ be a finite field extension of $K$. Let
$\widetilde R$ be the integral closure of $R$ in $L$. Suppose that
$A\otimes_R\widetilde R=\widetilde R^{[2]}$. Then, $A=R^{[2]}$.
\end{theorem}

Now using the fact that separable $\A^2$-forms are actually $\A^2$-fibrations
(we will give a proof in the next section), as an application of
Theorem~\ref{theorem:DVR}, they have established the following
\cite[Theorem 2.9]{GG}:

\begin{theorem}\label{theorem:separable}
Separable $\A^2$-forms over $\Spec R$, where $R$ is a Dedekind domain
containing a field $k$ are Zariski locally trivial.
\end{theorem}

Thus the above theorem connects the study of Question~\ref{question:forms},
with the study on Conjecture~\ref{conjecture:DW}. In the next section we will
discuss a more general version of Theorem~\ref{theorem:separable} which
answers Question~\ref{question:forms}, over one dimensional locally
Noetherian normal schemes:

\begin{theorem}\label{theorem:main-intro}
Let $X$ be an integral one dimensional locally Noetherian normal scheme,
then \'etale locally trivial $\A^2$-forms over $X$ are Zariski locally
trivial.
\end{theorem}

The proof of the above theorem is similar to that of
Theorem~\ref{theorem:separable} and can be deduced using the ideas in
\cite[Theorems 2.5, 2.9]{GG}. In the next section, we will discuss it in
detail.

\section{\texorpdfstring{\'Etale locally trivial $\A^2$-forms}{Etale locally trivial A2-forms}}

\begin{lemma}\label{lemma:fibration}
Let $V\to\Spec R$ be an \'etale locally trivial $\A^2$-form, then $V$ is an
$\A^2$-fibration over $\Spec R$.
\end{lemma}

\begin{proof}
Let $S=\Spec R$ and $\{U_i\to S\}_{i\in I}$ be an \'etale covering of
$\Spec R$ such that $V_{U_i}:=V\times_S U_i\cong\A^2_{U_i}$ for every $i$.
Therefore, for every $i$, the morphism $V_{U_i}\to U_i$ is affine, flat and
of finite presentation. Since every \'etale covering is an fpqc covering
by \cite[Lemmas 35.23.15, 35.23.17 and 35.23.20, Tags 02L5, 02L2 and
02L0]{Stacks}, $V\to S$ is affine, flat and is of finite presentation.

Let $\p\in\Spec R$. Since the family $\{U_i\to S\}_{i\in I}$ is jointly
surjective, there exist an index $i$ and a point $u\in U_i$ lying over $\p$.
Since $U_i\to S$ is \'etale, the residue-field
\[
  L:=\kappa(u)
\]
is separable over $\kappa(\p)$. Now since $V\times_S U_i\cong\A^2_{U_i}$ we
have
\[
  V_{\p}\times_{\Spec\kappa(\p)}\Spec L\cong\A^2_L,
\]
where $V_{\p}$ is the fiber over $\p\in S$. Thus $V_{\p}$ is a separable
$\A^2$-form over the field $\kappa(\p)$. Therefore, by \cite{Kambayashi}
\[
  V_{\p}\cong\A^2_{\kappa(\p)}.
\]
Since this holds for every $\p\in S=\Spec R$, $V\to\Spec R$ is an
$\A^2$-fibration.
\end{proof}

We now observe a result (Lemma~\ref{lemma:key}) which is an important
ingredient to prove Theorem~\ref{theorem:main-intro}. It is essentially the
key step to prove \cite[Theorem 2.5]{GG}. The following two results will be
used to prove Lemma~\ref{lemma:key}.

\begin{theorem}\label{theorem:AEH}
(\cite[2.11]{AEH}) Let $k$ be a field and $R$ a normal domain such that
$k\subseteq R\subseteq k^{[n]}$. If $\trdeg_k R=1$, then $R\cong k^{[1]}$.
\end{theorem}

\begin{lemma}\label{lemma:degree}
(\cite[Theorem 2.7]{BD}, \cite[Corollary 4.9]{Asanuma}) Let $B$ be a DVR
with uniformizing parameter $t$. Let $\kappa:=B/tB$ be the residue field of
$B$, and let $L:=B[1/t]$ be the field of fractions of $B$. Let
$X_1,Y_1\in B[U,V]\cong B^{[2]}$, and let $\overline X_1,\overline Y_1$
denote their respective images in $\kappa[U,V]$. Suppose that
$\overline X_1,\overline Y_1\notin\kappa$ and
$L[X_1,Y_1]=L[U,V]$. Then either
$\deg\overline X_1\mid\deg\overline Y_1$ or
$\deg\overline Y_1\mid\deg\overline X_1$, where $\deg$ denotes the total
degree with respect to $U$ and $V$.
\end{lemma}

\begin{lemma}\label{lemma:key}
Let $A$ be an $\A^2$-fibration over $R$, where $(R,\pi)$ is a discrete
valuation ring. If there is another discrete valuation ring $(S,\eta)$
containing $(R,\pi)$ such that $\eta S\cap R=\pi R$,
$R/\pi R\hookrightarrow S/\eta S$ is an algebraic field extension, and
$A\otimes_R S\cong S^{[2]}$, then $A\cong R^{[2]}$.
\end{lemma}

\begin{proof}
The proof of the above lemma is essentially the same as that of
\cite[Theorem 2.5]{GG}. For sake of completeness, we briefly discuss the
proof here. Since $A$ is an $\A^2$-fibration over $R$, there exist
$X_1,Y_1,X_0,Y_0\in A$ such that
\begin{equation}\tag{a}\label{eq:a}
  A\left[\frac1\pi\right]=K[X_1,Y_1]
\end{equation}
and
\begin{equation}\tag{b}\label{eq:b}
  \frac{A}{\pi A}
  =\left(\frac R{\pi R}\right)[\overline X_0,\overline Y_0]
  =\kappa[\overline X_0,\overline Y_0],
\end{equation}
where $\overline X_0$ and $\overline Y_0$ denote the images of $X_0$ and
$Y_0$ in $A/\pi A$, $K$ the fraction field of $R$ and $\kappa$ the residue
field of $R$.

Since $A$ is a finitely generated $R$-algebra, there exist
$t_1,\ldots,t_m\in A$ such that $A=R[t_1,\ldots,t_m]$. Since
$A/\pi A\cong\kappa^{[2]}$, we may assume that $t_i\notin\pi A$ for every
$i$, $1\leq i\leq m$. By \eqref{eq:a}, for each $i$ there exist an integer
$n_i\geq0$ and a polynomial $q_i\in R^{[2]}$ such that
\[
  t_i=\frac{q_i(X_1,Y_1)}{\pi^{n_i}},
  \qquad q_i(X_1,Y_1)\notin\pi R[X_1,Y_1].
\]
Set
\[
  N_{X_1,Y_1}:=\sum_{i=1}^m n_i.
\]
Note that if $N_{X_1,Y_1}=0$, then
\[
  A=R[X_1,Y_1]\cong R^{[2]}.
\]
We now show that, for every pair $X,Y\in A$ satisfying
\[
  A\left[\frac1\pi\right]=K[X,Y]
  \qquad\text{and}\qquad N_{X,Y}>0,
\]
there exists a modified pair $\widetilde X,\widetilde Y\in A$ such that
\[
  A\left[\frac1\pi\right]=K[\widetilde X,\widetilde Y]
  \qquad\text{and}\qquad
  N_{\widetilde X,\widetilde Y}<N_{X,Y}.
\]
Therefore, by induction on $N_{X,Y}$, we can show that $A\cong R^{[2]}$.

If $\trdeg_{\kappa}(\kappa[\overline X_1,\overline Y_1])$ is zero, then we
can reduce $N_{X_1,Y_1}$ similarly as in \cite[Theorem 2.5]{GG}.

If $\trdeg_{\kappa}(\kappa[\overline X_1,\overline Y_1])=2$, then
$N_{X_1,Y_1}=0$ and hence $A\cong R^{[2]}$.

We now consider the case when
$\trdeg_{\kappa}(\kappa[\overline X_1,\overline Y_1])=1$. Then, by
Theorem~\ref{theorem:AEH}, the normalization of
$\kappa[\overline X_1,\overline Y_1]$ in
$\frac A{\pi A}=\kappa[\overline X_0,\overline Y_0]$ is isomorphic to
$\kappa^{[1]}$. Hence, for some $W\in A/\pi A$, we have
\begin{equation}\tag{c}\label{eq:c}
  \kappa[\overline X_1,\overline Y_1]
  \hookrightarrow\kappa[W]
  \hookrightarrow\frac A{\pi A}
  =\kappa[\overline X_0,\overline Y_0].
\end{equation}
Let
\[
  d_{X_1}:=\deg_W\overline X_1
  \qquad\text{and}\qquad
  d_{Y_1}:=\deg_W\overline Y_1.
\]

Since $A\otimes_R S\cong S^{[2]}$, we have
$A_{(\eta)}:=A\otimes_R S=S[u,v]\cong S^{[2]}$ for some
$u,v\in A\otimes_R S$. Let $\kappa_1:=S/\eta S$. For any
$a\in A_{(\eta)}$, let $\widehat a$ denote its image in
$A_{(\eta)}/\eta A_{(\eta)}$. Since $R\cap\eta S=\pi R$, therefore
$\kappa\subseteq\kappa_1$ and
\[
  A_{(\eta)}/\eta A_{(\eta)}
  =A/\pi A\otimes_{\kappa}\kappa_1
  =\kappa_1[\widehat X_0,\widehat Y_0].
\]
Further, since $A_{(\eta)}=S[u,v]$, we obtain
\begin{equation}\tag{d}\label{eq:d}
  A_{(\eta)}/\eta A_{(\eta)}
  =\kappa_1[\widehat X_0,\widehat Y_0]
  =\kappa_1[\widehat u,\widehat v].
\end{equation}
Now from \eqref{eq:c} we get $\kappa_1$ gives
\[
  \kappa_1[\widehat X_1,\widehat Y_1]
  \hookrightarrow\kappa_1[\widehat W]
  \hookrightarrow\kappa_1[\widehat X_0,\widehat Y_0]
  =\kappa_1[\widehat u,\widehat v].
\]
Since $\kappa_1/\kappa$ is algebraic, we have $\widehat W$ is
transcendental over $\kappa_1$. Now note that
\begin{equation}\tag{e}\label{eq:e}
  \begin{aligned}
    \deg_{(\widehat u,\widehat v)}\widehat X_1
      &=\deg_{(\widehat u,\widehat v)}\widehat W\cdot d_{X_1},\\
    \deg_{(\widehat u,\widehat v)}\widehat Y_1
      &=\deg_{(\widehat u,\widehat v)}\widehat W\cdot d_{Y_1}.
  \end{aligned}
\end{equation}
Let $S[1/\eta]=L$. Therefore,
\[
  \begin{aligned}
    A_{(\eta)}\left[\frac1\eta\right]
      &=A\otimes_R L\\
      &=(A\otimes_R K)\otimes_K L\\
      &=K[X_1,Y_1]\otimes_K L\\
      &=L[X_1,Y_1].
  \end{aligned}
\]
Since $A_{(\eta)}=S[u,v]$, it follows that
\begin{equation}\tag{f}\label{eq:f}
  A_{(\eta)}\left[\frac1\eta\right]
  =L[X_1,Y_1]=L[u,v].
\end{equation}
If $d_{X_1}$ or $d_{Y_1}$ is zero, then we can reduce $N_{X_1,Y_1}$ using
similar ideas in \cite[Theorem 1]{Sathaye} (see the last paragraph of the
proof of \cite[Theorem 2.5]{GG}). Now suppose that $d_{X_1}\neq0$ and
$d_{Y_1}\neq0$. This is equivalent to the fact that
$\widehat X_1,\widehat Y_1\notin\kappa_1$. By \eqref{eq:f} and
Lemma~\ref{lemma:degree}, either
\[
  \deg_{(\widehat u,\widehat v)}\widehat X_1
  \mid\deg_{(\widehat u,\widehat v)}\widehat Y_1
\]
or
\[
  \deg_{(\widehat u,\widehat v)}\widehat Y_1
  \mid\deg_{(\widehat u,\widehat v)}\widehat X_1.
\]
Using \eqref{eq:e}, we conclude that either
\[
  d_{X_1}\mid d_{Y_1}
  \qquad\text{or}\qquad
  d_{Y_1}\mid d_{X_1},
\]
because $\deg_{(\widehat u,\widehat v)}\widehat W\neq0$. Now by similar
$W$-degree reduction argument of Sathaye, \cite[Theorem 1]{Sathaye}, as
invoked in the proof of \cite[Theorem 2.5]{GG}, we get a pair of
coordinates $X_2,Y_2$ of $K[X_1,Y_1]$ such that $X_2,Y_2\in A$ and either
$d_{X_2}=0$ or $d_{Y_2}=0$. Thus we finally get a pair of coordinates
$X'_2,Y'_2$ of $K[X_1,Y_1]$ such that $X'_2,Y'_2\in A$ and
$N_{X'_2,Y'_2}<N_{X_1,Y_1}$. Therefore, by induction on $N_{X,Y}$, we can
conclude that $A\cong R^{[2]}$.
\end{proof}

We now prove Theorem~\ref{theorem:main-intro}.

\begin{theorem}\label{theorem:main}
Let $X$ be an integral one dimensional locally Noetherian normal scheme,
then \'etale locally trivial $\A^2$-forms over $X$ are Zariski locally
trivial.
\end{theorem}

\begin{proof}
Let $V\to X$ be an \'etale locally trivial $\A^2$-form on $X$. We first
note that since $X$ has a Zariski open covering by $\Spec R_i$, where $R_i$
is a Dedekind domain, replacing $V$ be $V_i:=V\times_X\Spec R_i$, it is
enough to prove that $V_i\to\Spec R_i$ is Zariski locally trivial
$\A^2$-form. So without loss of generality we assume that $X=\Spec R$,
where $R$ is a Dedekind domain. By Lemma~\ref{lemma:fibration}, $V$ is an
$\A^2$-fibration over $\Spec R$ and in particular $V=\Spec A$ for a
finitely generated $R$-algebra $A$. Let
$\{\Spec S_i\to\Spec R\}_{i\in I}$ be an trivializing \'etale covering.
Therefore, for every $\p\in\Spec R$, there exists $\q\in\Spec S_i$ for
some $i$, such that $R_{\p}\hookrightarrow(S_i)_{\q}$ is an \'etale
extension such that $\q(S_i)_{\q}\cap R_{\p}=\p R_{\p}$. Now since
$V\times_{\Spec R}\Spec S_i\cong\A^2_{S_i}$, we have
\begin{equation}\label{eq:local-trivialization}
  A_{\p}\otimes_{R_{\p}}(S_i)_{\q}\cong(S_i)_{\q}^{[2]}.
\end{equation}
If $\p=(0)$, as $A$ is $\A^2$-fibration over $R$, we have
$A_{(0)}\cong K^{[2]}$, where $K$ is the fraction field of $R$.
If $\p\neq(0)$, then $R_{\p}$ is a discrete valuation ring. Now since
$\Spec(S_i)_{\q}\to\Spec(R)_{\p}$ is \'etale, $(S_i)_{\q}$ is a
discrete valuation ring. Hence $A_{\p}$ is an $\A^2$-fibration over a DVR
$R_{\p}$, and $(S_i)_{\q}$ is a DVR containing $R_{\p}$ such that
$\q(S_i)_{\q}\cap R_{\p}=\p R_{\p}$,
$(S_i)_{\q}/\q(S_i)_{\q}$ is an algebraic field extension of
$R_{\p}/\p R_{\p}$ (in fact finite separable), and
\eqref{eq:local-trivialization} holds. Thus by Lemma~\ref{lemma:key},
$A_{\p}\cong R_{\p}^{[2]}$. Since $\p\in\Spec R$ is arbitrary,
$A\cong(\Sym_R(I))^{[1]}$ where $I$ is an invertible ideal of $R$
(cf.\ \cite{BCW}), and thus $V=\Spec A$ is a Zariski locally trivial
$\A^2$-form over $\Spec R$.
\end{proof}

\end{document}